\documentclass[11pt,a4paper,reqno]{amsart}
\usepackage[hmargin=30mm,top=28mm,bottom=30mm,headheight=16pt]{geometry}
\usepackage[T1]{fontenc}
\usepackage{lmodern}

\usepackage{amssymb,microtype,needspace}
\usepackage{graphicx}
\IfFileExists{figures/01-kelvin.pdf}{}{%
  \usepackage{tikz}
  \usetikzlibrary{arrows.meta}
}
\usepackage[hidelinks]{hyperref}
\usepackage[figure]{hypcap}
\newtheorem{theorem}{Theorem}[section]
\numberwithin{equation}{section}
\newcommand{\R}{\mathbb R}
\newcommand{\T}{\mathbb T}
\newcommand{\eps}{\varepsilon}
\title[Loss of global H\"older regularity for planar Euler]{Instantaneous loss of global H\"older regularity for the two-dimensional Euler equations}

\author[M. Guo]{Maotuo Guo\textsuperscript{1}}
\author[S. Xiong]{Shiyang Xiong\textsuperscript{2}}
\author[C. Zhao]{Chuankai Zhao\textsuperscript{3}}

\newcommand{\authoremail}[1]{\href{mailto:#1}{\texttt{#1}}}
\thanks{\textsuperscript{1}School of Science, Harbin University of Science and
Technology,\newline Harbin 150080, P.~R.~China (\authoremail{18813122370@163.com}).}
\thanks{\textsuperscript{2}Corresponding author. School of Mathematical Sciences,
Shanghai Jiao Tong University,\newline Shanghai 200240, P.~R.~China
(\authoremail{XiongSY2026@sjtu.edu.cn}).}
\thanks{\textsuperscript{3}School of Mathematics, Statistics and Mechanics,
Beijing University of Technology,\newline Beijing 100124, P.~R.~China
(\authoremail{chuankaizhao@amss.ac.cn}).}
\hypersetup{
  pdftitle={Instantaneous loss of global H\"older regularity for the two-dimensional Euler equations},
  pdfauthor={Maotuo Guo, Shiyang Xiong, Chuankai Zhao}
}
\date{}
\newtheorem{lemma}[theorem]{Lemma}
\newtheorem{proposition}[theorem]{Proposition}

\begin{document}
\setlength{\jot}{3pt}
\setlength{\abovedisplayskip}{6pt plus 2pt minus 2pt}
\setlength{\belowdisplayskip}{6pt plus 2pt minus 2pt}
\setlength{\abovedisplayshortskip}{1pt plus 2pt}
\setlength{\belowdisplayshortskip}{6pt plus 2pt minus 2pt}
\clubpenalty=10000
\widowpenalty=10000
\displaywidowpenalty=10000
\begin{abstract}
For each $0<\alpha<1$ we construct a solution of the two-dimensional Euler equations that loses global $C^\alpha$ regularity at every positive time. The initial velocity can be arbitrarily small in $C^\alpha\cap L^2$ and is a $C^\alpha$ limit of smooth compactly supported fields. The solution is unique in the admissible class, conserves energy, remains smooth on compact sets and belongs to $C^\beta$ for every $0<\beta<\alpha$. For a different, compactly supported initial velocity, the $C^\alpha$ seminorm diverges on every disk about the origin as $t\downarrow0$. For smooth data supported in the unit disk we obtain norm inflation with arbitrarily small $L^q$ vorticity precisely in the range $1\le q<2/(1-\alpha)$. We localize a tilted Kelvin wave near a stationary particle of a finite-energy flow whose velocity gradient there is a simple shear.
\end{abstract}
\maketitle
\section{Introduction}

Let $0<\alpha<1$. Can the velocity of a two-dimensional ideal fluid lose its $C^\alpha$ regularity while remaining smooth on every compact subset of the plane? We show that this can happen at every positive time, even for an initial velocity that can be approximated in $C^\alpha$ by smooth compactly supported fields.

We consider the incompressible Euler equations on $\R^2$,
\begin{equation}\label{eq:E}
\left\{\begin{aligned}
  & \partial_tu+u\cdot\nabla u+\nabla p=0,\\
  & \nabla\cdot u=0,\\
  & u|_{t=0}=u_0.
\end{aligned}\right.
\end{equation}
In three dimensions, Bardos and Titi \cite[Theorem~2.2(iii)]{BT} exhibited an explicit loss of H\"older regularity for the velocity. In their shear flow
\[
 u(x,t)=\big(f(x_2),0,g(x_1-tf(x_2))\big),
\]
one may take both periodic profiles to agree with $|s|^\alpha$ near $s=0$. At $x_1=0$ the third component then behaves like $|t|^\alpha|x_2|^{\alpha^2}$ near the origin. This loss results from the composition of two $C^\alpha$ profiles.

In the plane the transported quantity is the scalar vorticity $\omega=\partial_1u_2-\partial_2u_1$. Conservation of its $L^q$ norms gives a simple obstruction to loss of regularity of the velocity. Indeed, put $q_\alpha=2/(1-\alpha)$. For smooth finite-energy solutions with $\omega_0\in L^{q_\alpha}$, Morrey's inequality and the Biot--Savart law \cite{MB} give
\begin{equation}\label{eq:morrey}
 [u(\cdot,t)]_{C^\alpha}\le C_\alpha\|\nabla u(\cdot,t)\|_{L^{q_\alpha}}
 \le C_\alpha\|\omega_0\|_{L^{q_\alpha}}.
\end{equation}
This argument applies just as well to solutions that transport vorticity and satisfy the Biot--Savart law. On the torus, for instance, the bounded vorticities of Elgindi and Jeong \cite[\href{https://arxiv.org/pdf/1603.07820v2\#page=2}{Theorem~2}]{EJ} and Jeong \cite{Jeong} control the velocity in every $C^\alpha$, even as the $H^1$ norm of the vorticity becomes unbounded in the first example and its gradient loses integrability in the second.

Even outside the class of bounded vorticities, the same obstruction arises. C\'ordoba, Mart\'inez-Zoroa and O\.za\'nski \cite[\href{https://arxiv.org/pdf/2210.17458v3\#page=4}{Theorem~2}]{CMO} constructed solutions on $\R^2$ with $\omega_0\in H^\alpha$ for which $\omega(\cdot,t)\notin H^\sigma$ at every $t>0$ and every $\sigma>\alpha(2-\alpha)/(2-\alpha^2)$. Yet the embedding $H^\alpha(\R^2)\hookrightarrow L^{q_\alpha}(\R^2)$ and \eqref{eq:morrey} yield
\[
 \sup_{t\ge0}[u(\cdot,t)]_{C^\alpha}\le C_\alpha\|\omega_0\|_{H^\alpha}.
\]
The velocity thus retains the very exponent $\alpha$ at which the vorticity loses Sobolev regularity.

\subsection{Loss of global H\"older regularity}

In our first result we impose the H\"older condition directly on the initial velocity. For an open set $D\subset\R^2$ we write
\[
 [v]_{C^\alpha(D)}
 =\sup_{\substack{x,y\in D\\x\ne y}}\frac{|v(x)-v(y)|}{|x-y|^\alpha}.
\]
We omit $D$ when $D=\R^2$ and set $\|v\|_{C^\alpha}=\|v\|_{L^\infty}+[v]_{C^\alpha}$. Let $B_r$ denote the open disk of radius $r$ centered at the origin. A distributional solution of \eqref{eq:E} is \emph{admissible} if it is weakly continuous in $L^2$, takes the prescribed initial value and satisfies $\|u(t)\|_{L^2}\le\|u_0\|_{L^2}$ throughout its interval of existence.

\begin{samepage}
\begin{theorem}\label{th:global}
For every $0<\alpha<1$ and $\eps>0$ there exists a divergence-free $u_0\in C^\infty_{\rm loc}(\R^2)\cap L^2(\R^2)$, approximable in $C^\alpha(\R^2)$ by smooth compactly supported fields, such that
\[
 \|u_0\|_{C^\alpha(\R^2)}+\|u_0\|_{L^2(\R^2)}<\eps.
\]
For this datum, \eqref{eq:E} has a unique admissible solution on every finite time interval. The solution conserves energy and, for every $0<\beta<\alpha$, satisfies
\[
 u\in C([0,\infty);L^2\cap C^\beta).
\]
Moreover, for every $R>0$ and every integer $k\ge0$,
\[
 u\in C([0,\infty);C^k(\overline B_R)).
\]
Nevertheless, at every positive time $t>0$,
\begin{equation}\label{eq:loss}
 [u(\cdot,t)]_{C^\alpha(\R^2)}=\infty.
\end{equation}
\end{theorem}
\end{samepage}

Fix $t>0$ and let $(x_j,y_j)$ be any sequence of pairs along which the quotients in \eqref{eq:loss} tend to infinity. Boundedness of the velocity implies $|x_j-y_j|\to0$, and smoothness on compact sets then forces both points to escape to infinity. On these very pairs we have
\[
 \frac{|u_0(x_j)-u_0(y_j)|}{|x_j-y_j|^\alpha}\longrightarrow0.
\]
Indeed, approximation in $C^\alpha$ by smooth compactly supported fields gives this limit uniformly over all pairs whose separation tends to zero.

The approximation hypothesis rules out a familiar source of discontinuity at $t=0$. Cheskidov and Shvydkoy \cite[\href{https://arxiv.org/pdf/0904.2196v1\#page=3}{Proposition~2.1}]{CS} exhibited periodic data for which weak solutions fail to converge strongly to their initial value in Besov spaces including $B^\alpha_{\infty,\infty}=C^\alpha$. As the traveling waves of Yu, Li and Wu \cite{YLW} illustrate, even the shear $u=(1,f(x_1-t))$ on $\T^2$ can have this property while its H\"older seminorm stays constant. For the data of Theorem~\ref{th:global}, translations are continuous in $C^\alpha$, and the solution retains every lower H\"older exponent.

\subsection{Compactly supported initial velocities}

How much of this growth can occur in a bounded region? We first take smooth initial velocities supported in $B_1$. For $q_\alpha\le q\le\infty$, H\"older's inequality in \eqref{eq:morrey} gives
\[
 \sup_{t\ge0}[u(\cdot,t)]_{C^\alpha}
 \le C_\alpha |B_1|^{1/q_\alpha-1/q}\|\omega_0\|_{L^q}.
\]
The exponent $q_\alpha$ is sharp for this estimate.

\begin{samepage}
\begin{theorem}\label{th:smooth}
Let $0<\alpha<1$, $1\le q<q_\alpha$ and $\eps,\tau,M>0$. There exist a divergence-free $u_0\in C_c^\infty(B_1;\R^2)$ and a time $0<t_*<\tau$ such that the global smooth solution satisfies
\[
 \begin{gathered}
 \|u_0\|_{C^\alpha}+\|u_0\|_{L^2}+\sup_{t\ge0}\|\omega(\cdot,t)\|_{L^q}<\eps,\\
 {}[u(\cdot,t_*)]_{C^\alpha}>M.
 \end{gathered}
\]
\end{theorem}
\end{samepage}

In particular, taking $q=2$ allows both the kinetic energy and the enstrophy to be arbitrarily small.

Letting $q$ tend to $q_\alpha$ from below gives a single sequence of smooth solutions with $\|u_j(0)\|_{C^\alpha}\to0$ and times $t_j\downarrow0$ such that
\[
 [u_j(\cdot,t_j)]_{C^\alpha}\longrightarrow\infty.
\]
For every $0\le\beta<\alpha$, the same sequence satisfies
\[
 \sup_{t\ge0}\|u_j(\cdot,t)\|_{C^\beta}\longrightarrow0.
\]
Here $C^0$ carries the supremum norm. We give the short argument at the end of Section~\ref{sec:peak}.

In Theorem~\ref{th:smooth} the initial velocity depends on the prescribed size and time of growth. To obtain arbitrarily large quotients for a \emph{single} initial velocity, we place a sequence of shrinking copies of these flows near the origin.

\begin{samepage}
\begin{theorem}\label{th:local}
Let $0<\alpha<1$, $1\le q_0<q_\alpha$ and $\eps>0$. There exists a divergence-free velocity $u_0\in \overline{C_c^\infty(\R^2)}^{\,C^\alpha}$ with compact support in $B_1$, smooth away from the origin, for which \eqref{eq:E} admits a global energy-conserving solution $u$. For each $0<\beta<\alpha$ we have $u\in C([0,\infty);L^2\cap C^\beta)$. The initial velocity and the vorticity satisfy
\[
 \|u_0\|_{C^\alpha}+\|u_0\|_{L^2}+\sup_{t\ge0}\|\omega(\cdot,t)\|_{L^{q_0}}<\eps.
\]
For every $1\le q<q_\alpha$ we also have
\[
 \sup_{t\ge0}\|\omega(\cdot,t)\|_{L^q}<\infty.
\]
For every $r>0$ one has
\begin{equation}\label{eq:local}
 \lim_{t\downarrow0}[u(\cdot,t)]_{C^\alpha(B_r)}=\infty .
\end{equation}
\end{theorem}
\end{samepage}

For every $M>0$ and $r>0$, \eqref{eq:local} gives $[u(\cdot,t)]_{C^\alpha(B_r)}>M$ throughout some interval $(0,\tau)$. It does not say that the seminorm is infinite at a fixed positive time. We do not know whether the solution of Theorem~\ref{th:local} is unique. If we allow gaps between the intervals of growth, we can arrange uniqueness in the admissible class.

\begin{samepage}
\begin{theorem}\label{th:sparse}
There exists a different datum with the same support, regularity and smallness properties as in Theorem~\ref{th:local} for which the admissible solution is unique on every finite time interval. It conserves energy and satisfies the same continuity and vorticity estimates as in Theorem~\ref{th:local}. For every $r>0$ and $\tau>0$ it satisfies
\[
 \operatorname*{ess\,sup}_{0<t<\tau}[u(\cdot,t)]_{C^\alpha(B_r)}=\infty.
\]
\end{theorem}
\end{samepage}

The uniqueness assertion depends on the choice of the initial velocity. Indeed, for each $2<p<\infty$, Mengual \cite{Mengual} constructed finite-energy data with vorticity in $L^1\cap L^p$ admitting infinitely many bounded admissible solutions. For our data, the rate of approximation by smooth solutions will be essential.

\subsection{Main ideas of the proof}

Bourgain and Li \cite{BLS} obtained norm inflation in the critical Sobolev space by using large deformation of the flow map to amplify the vorticity gradient. At integer orders of differentiability of the velocity, strong ill-posedness was proved by Bourgain and Li \cite{BL} and Elgindi and Masmoudi \cite{EM}. More recently, Shikh Khalil obtained related results for the velocity in $B^1_{\infty,q}$, $1<q<\infty$, and for the vorticity in $\mathrm{BMO}$ \cite{SK1,SK2}. For the velocity in $C^\alpha$, increasing the frequency of the vorticity alone has the opposite effect.

Indeed, consider a vorticity wave of amplitude $a$ and wave vector $\xi$. Its velocity has amplitude $a/|\xi|$. Across half a wavelength the H\"older quotient is therefore of order
\[
 a|\xi|^{\alpha-1}.
\]
Differential rotation in \cite{CMO} increases the radial frequency of the wave and hence the Sobolev norm of the vorticity. Since $\alpha-1<0$, we start with a large transverse frequency and arrange for the shear to cancel it at a prescribed time.

\begin{figure}[!htb]
  \centering
\IfFileExists{figures/01-kelvin.pdf}{%
  \includegraphics[width=.96\linewidth]{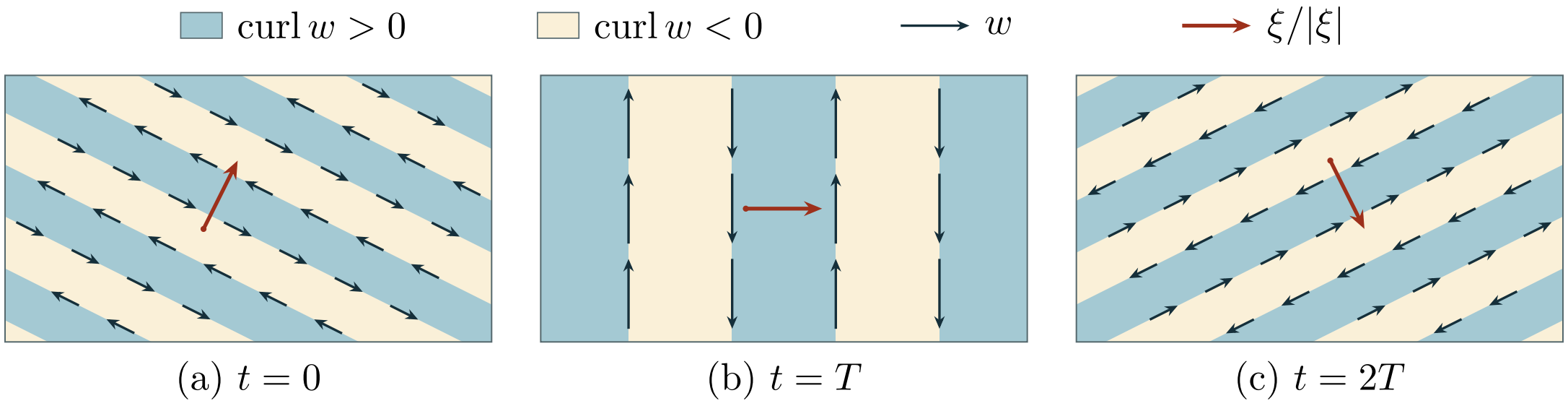}%
}{%
  \begin{tikzpicture}[x=1cm,y=1cm,font=\small,
         vel/.style={line width=.63pt,draw=kvInk,-{Stealth[length=1.15mm,width=.96mm]}},
         wave/.style={line width=1pt,draw=kvRed,-{Stealth[length=1.66mm,width=1.34mm]}}]
    \definecolor{kvInk}{HTML}{152F3A}
    \definecolor{kvPos}{HTML}{A4C9D3}
    \definecolor{kvNeg}{HTML}{FAF0D8}
    \definecolor{kvRed}{HTML}{9D301B}
    \definecolor{kvFrame}{HTML}{56696E}
    \filldraw[fill=kvPos,draw=kvFrame,line width=.32pt] (-5.53,1.56) rectangle ++(.38,.235);
    \node[anchor=west,inner sep=0pt] at (-5.02,1.675) {$\mathrm{curl}\,w>0$};
    \filldraw[fill=kvNeg,draw=kvFrame,line width=.32pt] (-2.26,1.56) rectangle ++(.38,.235);
    \node[anchor=west,inner sep=0pt] at (-1.75,1.675) {$\mathrm{curl}\,w<0$};
    \draw[vel] (1.07,1.675) -- ++(.63,0);
    \node[anchor=west,inner sep=0pt] at (1.83,1.675) {$w$};
    \draw[wave] (3.65,1.675) -- ++(.63,0);
    \node[anchor=west,inner sep=0pt] at (4.42,1.675) {$\xi/|\xi|$};
    \foreach \slope/\xoff/\lab/\instant in {2/-4.91/a/0,0/0/b/T,-2/4.91/c/2T}{
      \begin{scope}[shift={(\xoff,0)}]
        \pgfmathsetmacro{\normv}{sqrt(1+\slope*\slope)}
        \pgfmathsetmacro{\ang}{atan(\slope)}
        \begin{scope}
          \clip (-2.23,-1.22) rectangle (2.23,1.22);
          \fill[kvNeg] (-2.23,-1.22) rectangle (2.23,1.22);
          \begin{scope}[rotate=\ang]
            \foreach \j in {-2,...,2}{
              \fill[kvPos] ({(1.90*\j-.475)/\normv},-3.0)
                       rectangle ({(1.90*\j+.475)/\normv},3.0);
            }
            \foreach \j in {-5,...,4}{
              \pgfmathsetmacro{\across}{(.95*\j+.475)/\normv}
              \pgfmathsetmacro{\half}{.32*cos(180*\j)/\normv}
              \ifnum\slope=0\relax
                \foreach \h in {-.78,0,.78}{
                  \draw[vel] (\across,{\h-\half}) -- (\across,{\h+\half});
                }
              \else
                \foreach \k in {-4,...,4}{
                  \pgfmathsetmacro{\along}{.568*\k}
                  \pgfmathsetmacro{\xx}{(\across-\slope*\along)/\normv}
                  \pgfmathsetmacro{\yy}{(\slope*\across+\along)/\normv}
                  \pgfmathtruncatemacro{\inside}{abs(\xx)<2.065 && abs(\yy)<1.118}
                  \ifnum\inside=1\relax
                    \draw[vel] (\across,{\along-\half}) -- (\across,{\along+\half});
                  \fi
                }
              \fi
            }
            \ifnum\slope=0\relax
              \def\kvpos{0}
            \else
              \def\kvpos{.284}
            \fi
            \draw[wave] (-.35,\kvpos) -- (.35,\kvpos);
            \fill[kvRed] (-.35,\kvpos) circle (.78pt);
          \end{scope}
        \end{scope}
        \draw[kvFrame,line width=.38pt] (-2.23,-1.22) rectangle (2.23,1.22);
        \node[inner sep=0pt] at (0,-1.57) {(\lab) \(t=\instant\)};
      \end{scope}
    }
  \end{tikzpicture}%
}
  \caption{A Kelvin wave in the shear $(y,0)$ with $T=2$ and $a,k>0$.
  The arrows for the perturbation velocity $w$ use the same scale in all
  three panels. At $t=T$, both the band spacing and the maximum speed
  $\|w\|_\infty$ are $\sqrt{5}$ times their initial values.}
  \label{fig:kelvin}
\end{figure}

The simplest illustration is the Orr mechanism for a Kelvin wave \cite{Orr,Kelvin}. On the shear $(y,0)$ take the vorticity perturbation $a\cos(kx+k(T-t)y)$, where $k\ne0$. Its velocity $w$ is tangent to the level sets of the perturbation. The shear has constant vorticity, so the superposition is an exact Euler flow, and
\[
 [w(\cdot,T)]_{C^\alpha}
 =(1+T^2)^{(1-\alpha)/2}[w(\cdot,0)]_{C^\alpha}.
\]
At $t=T$ the wave vector $\xi=k(1,T-t)$ has minimum length.
As Figure~\ref{fig:kelvin} shows, the vorticity bands are then widest
and $w$ has its largest amplitude.
For the role of this mechanism in inviscid damping near Couette flow see Bedrossian and Masmoudi \cite{BM}. A related choice of initial oscillations appears in Luo's work on norm inflation at negative regularity for Navier--Stokes \cite{LuoNS}.

The Couette flow has infinite energy, but we only need its velocity gradient along one trajectory. We choose a steady circular flow of finite energy that vanishes on a circle and has the Couette velocity gradient at the origin. Along this stationary trajectory the initial wave vector $N(1,T)$ evolves under the background flow exactly as in the Kelvin wave. We localize the initial oscillations about the origin by a Gaussian. In three dimensions one component can be passive, as in \cite{BT}, or approximately so, as in the axisymmetric construction of Luo \cite{Luo}. Here the wave changes the very flow that transports it. A displacement of order $N^{-1}$ already moves the wave by a substantial fraction of a wavelength.

To follow the phase we work in moving coordinates, as in the analysis of differential rotation in \cite{CMO,IJ}. The average we use is over all constant shifts of the initial phase. We transport the coordinates by this average velocity. Incompressibility then removes the large factor $N$ from the remaining nonlinear transport. The pressure projection in the new variables is controlled by an elliptic estimate whose constants depend on the deformation of the average flow. This lets us use a scale of analytic spaces as in \cite{Nirenberg,Nishida}, with a common time interval for all frequencies. Two nearby labels differing by half a wavelength suffice for the lower bound.

The second difficulty concerns time. The scaling $\lambda^{-\alpha}u(\lambda x,\lambda^{1-\alpha}t)$ preserves the H\"older seminorm and multiplies the $L^q$ norm of the vorticity by $\lambda^{1-\alpha-2/q}$. Together with smooth approximation this gives the range of exponents in Theorem~\ref{th:smooth}, but it also moves the time of growth towards zero. To prove Theorem~\ref{th:global} we need large quotients near \emph{any} prescribed time. By increasing $N$ as we shrink the packet, we can first prescribe an interval $|t-t_*|\le t_*/T$ of large quotients and then make the energy and the lower H\"older norms arbitrarily small on any given finite time interval.

For each $n\ge2$ we cover $[1/n,n]$ by finitely many intervals on each of which the quotient of the corresponding wave exceeds $n$ by a fixed margin. We place the waves far apart as in \cite{BLS,CMO}. The interactions can be made small enough to keep the quotients above $n$. Each positive time belongs to such an interval for every sufficiently large $n$.

After each finite sum of initial velocities has been chosen, we know the stability constant of its smooth evolution. Following the approximation argument of Galeati \cite{Galeati}, we make the remaining $L^2$ tail small enough that the relative energy estimate \cite{BDLS} forces every admissible solution to agree with the limit of the smooth evolutions.

For compactly supported data the centers approach the origin. Over the short interval assigned to each wave, we follow its center under the velocity induced by all the other waves. The common translation cancels from the velocity difference, leaving only the variation of the exterior velocity across the wave. The comparison is uniform over finite subsums. Consecutive intervals give \eqref{eq:local}, while a sparse subsequence leaves enough freedom to impose the smallness of the energy tails required for uniqueness.

In Section~\ref{sec:kelvin} we derive the equations in moving coordinates and establish analytic estimates uniform in the frequency. In Section~\ref{sec:peak} we estimate the velocity and prove Theorem~\ref{th:smooth}. Section~\ref{sec:global} is devoted to the proof of Theorem~\ref{th:global}. Finally, in Section~\ref{sec:local} we consider compactly supported initial velocities and prove Theorems~\ref{th:local} and~\ref{th:sparse}.

\section{A localized Kelvin wave}\label{sec:kelvin}

Fix $0<\alpha<1$. We first construct a smooth flow for which the velocity has small initial increments relative to those attained throughout a prescribed interval. The length of this interval must remain fixed as the frequency increases.

We write $\mathbb P$ for the Leray projection and $\mathbb Q=I-\mathbb P$ for the projection onto gradients. Set $x^\perp=(-x_2,x_1)$. With $\nabla^\perp=(-\partial_2,\partial_1)$ our conventions are
\[
 u=\nabla^\perp\psi=K*\omega,\qquad \Delta\psi=\omega,
\]
where $K(x)=x^\perp/(2\pi|x|^2)$ is the Biot--Savart kernel. We write $B_r(c)=c+B_r$ and use the sum norm on intersections of normed spaces.

\begin{samepage}
\begin{proposition}\label{prop:kelvin}
Let $0<\alpha<1$, $T\ge2$ and $H\ge T+1$. For $0<b\le b_0(T,H)$ and
all sufficiently large integers $N$ there is a global smooth planar Euler solution $U$ with
smooth compactly supported initial velocity such that
\begin{gather}
 \begin{gathered}
 \|U(0)\|_{C^\alpha}\le C_\alpha(1+bN^\alpha T^{\alpha-1}),\\
 \inf_{|t-T|\le1}[U(t)]_{C^\alpha(B_4)}\ge c_\alpha bN^\alpha,\end{gathered}\label{eq:peak}\\
 \sup_{0\le t\le H}\big(\|U(t)\|_{L^2}+\|U(t)\|_{L^\infty}
 +N^{-1}\|\nabla U(t)\|_{L^\infty}\big)\le C_{T,H}.\label{eq:uniform}
\end{gather}
Here $c_\alpha,C_\alpha>0$ depend only on $\alpha$. The threshold for $N$
may depend on $T,H,b,\alpha$.
\end{proposition}
\end{samepage}

\Needspace{7\baselineskip}
Consider the steady circular flow
\[
 u_*(x)=-\tfrac12 (|z|^2-1)e^{1-|z|^2}z^\perp,\qquad z=x+(0,1).
\]
This flow has finite energy and its acceleration is a radial gradient about $(0,-1)$.
Since $u_*(0)=0$ and $\nabla u_*(0)=e_1\otimes e_2$, $R u_*(x/R)$ tends to $(x_2,0)$
locally uniformly as $R\to\infty$. We use $u_*$ at unit scale, since we need only
its derivative at the origin. The flow map $X_*(a,t)$ fixes the origin.
For $\xi_0=(1,T)$ we have
\begin{equation}\label{eq:shear}
 \begin{aligned}
   \nabla_a X_*(0,t)&=I+t e_1\otimes e_2,\\
   (\nabla_a X_*(0,t))^{-T}\xi_0&=(1,T-t).
 \end{aligned}
\end{equation}
We take $\chi(a)=e^{-|a|^2}$ and prescribe, before a final smooth cutoff,
\begin{equation}\label{eq:packet}
 U(x,0)=u_*(x)-\frac{b}{N|\xi_0|^2}\nabla^\perp\big(\chi(x)\cos(N\xi_0\cdot x)\big).
\end{equation}
The leading term in the initial vorticity perturbation is
$bN\chi(x)\cos(N\xi_0\cdot x)$. Its velocity has size $O(b/T)$. We will show
that at two points near the stationary particle, separated by $O(N^{-1})$,
the velocity difference has size at least $b/2$ throughout $|t-T|\le1$.
One must follow the perturbed motion to locate these points, since even an
$O(b^2)$ error in position can exceed the wavelength.

By \eqref{eq:shear}, at time $T$ the background flow maps the line
$\xi_0\cdot a=0$ to a curve tangent to the vertical axis at the origin.

\subsection{Equations in moving coordinates}
Add a constant $\theta_0$ to the phase in \eqref{eq:packet}. We seek
the solutions for all $\theta_0$ at once, taking $X$ to be the flow of
their average over $\theta_0$.
The variables are $a\in\R^2$ and $\theta\in\T=\R/(2\pi\mathbb Z)$.
For a periodic function $f$ we set
\[
 \langle f\rangle(a,t)=\frac{1}{2\pi}\int_0^{2\pi}f(a,\theta,t)\,d\theta .
\]
With $X(a,0)=a$, write
\begin{equation}\label{eq:trace}
 \begin{aligned}
 X_t(a,t)&=u_*(X(a,t))+bV(a,t),\\
 U^{\theta_0}(X(a,t),t)&=X_t(a,t)+b\,w(a,N\xi_0\cdot a+\theta_0,t).
 \end{aligned}
\end{equation}
We take $U=U^0$.
Here $V$ is independent of $\theta$ and $\langle w\rangle=0$. We use the convention
$(\nabla v)_{ij}=\partial_j v_i$ and write $A=(\nabla_a X)^{-1}$, $J=\det\nabla_a X$. Set
\[
 \nabla_N=\nabla_a+N\xi_0\,\partial_\theta,\qquad
 \nabla_X=A^T \nabla_N.
\]
At $\theta=N\xi_0\cdot a+\theta_0$, the chain rule identifies $\nabla_X f$ with the
spatial gradient of the restriction of $f$ at $x=X(a,t)$. In particular, the
components $\partial_i^X=(\nabla_X)_i$ commute. Initially
\[
 V=0,\qquad w=-\frac{1}{N|\xi_0|^2}\nabla_N^\perp\big(\chi(a)\cos\theta\big).
\]

The choice of $X$ absorbs transport by the mean. The remaining
advection of $w$ involves
\[
  w\cdot \nabla_X w=(Aw)\cdot\nabla_a w+N(\xi_0\cdot Aw)\partial_\theta w .
\]
The large coefficient in the second term is determined by incompressibility.
When $\nabla_X\cdot w=0$, integration in $\theta$ gives
\[
 N\xi_0\cdot Aw=-\partial_\theta^{-1}\big((A^T\nabla_a)\cdot w\big),
\]
where the primitive has zero mean. We therefore write
\begin{equation}\label{eq:W}
 \mathcal N=(Aw)\cdot\nabla_a w
 -\partial_\theta^{-1}\big((A^T\nabla_a)\cdot w\big)\,\partial_\theta w .
\end{equation}
This formula defines $\mathcal N$ also before the constraint has been verified.

Let $\mathbb Q_X$ denote the gradient projection constructed below, so that
$\mathbb Q_X f$ is curl free with respect to $\nabla_X$ and $\nabla_X\cdot(I-\mathbb Q_X)f=0$.
It preserves each Fourier mode in $\theta$. Put
\[
 M=(\nabla u_*)(X),\qquad F=\nabla_X V=(\nabla_a V)A.
\]
We write $d=\operatorname{tr} F$ and couple the equation for $X$ in \eqref{eq:trace} to the system
\begin{equation}\label{eq:sys}
 \left\{\begin{aligned}
 &V_t=(2\mathbb Q_X-I)MV+b\mathbb Q_X\big((F-dI)V\big)-b(I-\mathbb Q_X)\langle \mathcal N\rangle,\\
 &w_t=(2\mathbb Q_X-I)(M+bF)w-b(I-\mathbb Q_X)\big(\mathcal N-\langle\mathcal N\rangle\big).
 \end{aligned}\right.
\end{equation}
We check first that a smooth solution of this system gives a solution of
Euler. The term $-dV$ inside the projection makes the divergence equation
particularly simple. Indeed, $\partial_j^X V_i=F_{ij}$ and $\nabla_X X_t=M+bF$.
Differentiating $A$ gives
\[
 [\partial_t,\partial_i^X]=-\sum_j(M+bF)_{ji}\partial_j^X.
\]
We also have
\[
 \begin{aligned}
  \nabla_X\cdot(MV)&=\operatorname{tr}(MF),\\
  \nabla_X\cdot((F-dI)V)&=\operatorname{tr}(F^2)-d^2,
 \end{aligned}
\]
since $\sum_i \partial_i^X F_{ij}=\partial_j^X d$ cancels the derivative of $d$. Thus
\[
 d_t=\nabla_X\cdot V_t-\operatorname{tr}((M+bF)F)=-bd^2 .
\]
Hence $d=0$, and $X$ preserves area since $\operatorname{tr}(M+bF)=bd$.

For the divergence of $w$ we use the identity
\[
 \sum_i\partial_i^X(M+bF)_{ij}=\partial_j^X\operatorname{tr}(M+bF)=0.
\]
Together with the commutator formula this gives
\[
 \partial_t(\nabla_X\cdot w)=\nabla_X\cdot(w_t-(M+bF)w)=0.
\]
The initial divergence vanishes by construction. Thus $\mathcal N=w\cdot \nabla_X w$.
At fixed $a,\theta_0$, time differentiation represents transport by
$X_t$. The remaining velocity $bw$ contributes $b(M+bF)w+b^2\mathcal N$, so the
material acceleration of $U^{\theta_0}$ is the restriction of
\[
 M u_*(X)+b(V_t+MV+w_t+(M+bF)w)+b^2 \mathcal N .
\]
The first term is a gradient by steadiness. By \eqref{eq:sys} the other terms sum to
\[
 b\mathbb Q_X\big(2MV+2(M+bF)w+bFV+b\mathcal N\big).
\]
The restriction is curl free on the plane and hence is the negative
gradient of a pressure. This proves the Euler equations
without any approximation of the phase.

\subsection{The pressure projection}
Let $\mathbb Q_N$ be the orthogonal projection in $L^2(\R^2\times\T)$ onto
the closure of the range of $\nabla_N$. Write
\[
 \mathbb Q(\eta)=\frac{\eta\otimes\eta}{|\eta|^2}\quad(\eta\ne0),
 \qquad \mathbb Q(0)=0
\]
for the symbol of $\mathbb Q$. On the Fourier side,
$\widehat{\mathbb Q_N f}(\eta,k)=\mathbb Q(\eta+kN\xi_0)\widehat f(\eta,k)$.
Thus $\mathbb Q_N$ is a contraction in every Sobolev norm, even near $\eta=-kN\xi_0$.
Define
\begin{equation}\label{eq:proj}
 \begin{aligned}
 L_X&=I-\mathbb Q_N+\mathbb Q_N(JAA^T)\mathbb Q_N,\\
 \mathbb Q_X f&=A^T L_X^{-1} \mathbb Q_N(JA f).
 \end{aligned}
\end{equation}
For a smooth, bi-Lipschitz, orientation-preserving $X$ we have
\[
 (L_X h,h)=\|(I-\mathbb Q_N)h\|_2^2+\|J^{1/2}A^T \mathbb Q_N h\|_2^2\ge c_X\|h\|_2^2 .
\]
Here $c_X>0$ depends only on the bi-Lipschitz bounds. The self-adjoint
operator $L_X$ is invertible and commutes with $\mathbb Q_N$. Thus $A^{-T}\mathbb Q_X f$ is a limit of fields of the form $\nabla_N g$,
which implies $\partial_1^X(\mathbb Q_X f)_2-\partial_2^X(\mathbb Q_X f)_1=0$. Moreover,
$\mathbb Q_N(JA(f-\mathbb Q_X f))=0$. The identity
$\nabla_N\cdot(JAh)=J \nabla_X\cdot h$ follows by differentiating the cofactors of
$\nabla_a X$ and proves the divergence assertion. These arguments require
no estimate on a scalar pressure at small frequencies.

For integers $m=3,4$ use the norms
\[
 \|f\|_{m,\rho}=\sum_{\gamma\in\mathbb N_0^3}
 \frac{\rho^{|\gamma|}}{\gamma!}\|\partial^\gamma f\|_{H^m(\R^2\times\T)} .
\]
Here $\partial^\gamma=\partial_{a_1}^{\gamma_1}\partial_{a_2}^{\gamma_2}\partial_\theta^{\gamma_3}$ and $\gamma!=\gamma_1!\gamma_2!\gamma_3!$. We adjoin
constants to the coefficient spaces, adding their absolute values to the norm.
The product estimate follows from Leibniz' rule and the Sobolev algebra
inequality. The projection $\mathbb Q_N$ has norm at most one. For
$0<\rho<\sigma\le1$ we have
\begin{equation}\label{eq:lossK}
 \|f\|_{4,\rho}\le \frac{C}{\sigma-\rho}\|f\|_{3,\sigma}
\end{equation}
since $\partial_\rho\|f\|_{3,\rho}=\sum_{i=1}^2\|\partial_{a_i} f\|_{3,\rho}+\|\partial_\theta f\|_{3,\rho}$
and the series is convex in $\rho$.

We prove the inverse bound in \eqref{eq:proj}. For functions of $X$, a subscript $*$ denotes
evaluation at $X_*$. For $0\le t\le H$, $X_*$ is rotation about $(0,-1)$
through the angle $-t(|z|^2-1)e^{1-|z|^2}/2$, with $z=a+(0,1)$.
Consequently $X_*-a$, $A_*-I$ and $M_*=(\nabla u_*)(X_*)$ are bounded in $\|\cdot\|_{4,2\rho_0}$
for some $\rho_0>0$. Indeed their extensions to a fixed complex strip
decay like a Gaussian on horizontal translates, so Cauchy's estimates apply.
Put $G_*=J_*A_*A_*^T$. For $L_* h=f$ we have
\[
 L_*\partial^\gamma h
 =\partial^\gamma f-
 \sum_{0<\nu\le\gamma}\binom{\gamma}{\nu}
 \mathbb Q_N\big((\partial^\nu G_*)\mathbb Q_N\partial^{\gamma-\nu}h\big).
\]
\Needspace{7\baselineskip}
Coercivity gives $\|h\|_{H^m}\le C_H\|f\|_{H^m}$ by induction, since
the sum contains only lower derivatives of $h$. This argument can first be
made with difference quotients, which commute with $\mathbb Q_N$. Applying the
$H^m$ estimate to this identity and summing up to any finite order gives
\[
 \|h\|_{m,\rho}\le C_H\|f\|_{m,\rho}
 +C_H\left(\sum_{|\gamma|\ge1}
 \frac{\rho^{|\gamma|}}{\gamma!}\|\partial^\gamma G_*\|_{H^m}\right)
 \|h\|_{m,\rho},
\]
with the same truncation on both norms of $h$. Decrease $\rho_0$ so the
second coefficient is at most $1/2$ for $\rho\le\rho_0$, and pass to the
limit. In particular $\mathbb Q_*=\mathbb Q_{X_*}$ is bounded in both norms uniformly in $N$.

For $\|X-X_*\|_{4,\rho}$ small, the map $X\circ X_*^{-1}$ is a small
Lipschitz perturbation of the identity. Inverting $\nabla_a X$ and $L_X$
by Neumann series in the $m=3$ spaces proves
\begin{equation}\label{eq:PiBound}
 \|\mathbb Q_X-\mathbb Q_*\|_{3,\rho\to3,\rho}
 \le C_H\|X-X_*\|_{4,\rho}.
\end{equation}
The resolvent identity gives the same estimate for any two such maps,
with their difference on the right. The constants and the radius of the neighborhood are independent
of $\rho,N$. Composition with $u_*$ or $\nabla u_*$ is smooth on this
neighborhood in the $m=4$ norm, with bounded derivatives of every fixed
order. In the expansion at $X_*$, the coefficients
$(\partial^\nu u_*)(X_*)/\nu!$ have norms in the same space bounded by $C_H^{|\nu|+1}$
by the same strip estimate, allowing a further small constant complex
translation of the argument of $u_*$.

\subsection{Uniform existence}
Write $X=X_*+bY$, $Z=(Y,V,w)$. Equations \eqref{eq:trace} and
\eqref{eq:sys} take the form
\begin{equation}\label{eq:mainK}
 Z_t=\mathcal L(t)Z+b\mathcal R(t,Z),
\end{equation}
where
\[
 \mathcal L(t)Z=\big(M_*Y+V,(2\mathbb Q_*-I)M_*V,(2\mathbb Q_*-I)M_*w\big).
\]
The operator $\mathcal L$ is bounded in both norms. On any fixed ball in
$\|\cdot\|_{4,\rho}$, for $b$ sufficiently small, $\mathcal R$ is bounded
and Lipschitz into $\|\cdot\|_{3,\rho}$ uniformly in $N,b,\rho,t$. Indeed,
the first component of $\mathcal R$ is
\[
 \int_0^1 (1-\sigma)\nabla^2 u_*(X_*+\sigma bY)[Y,Y]\,d\sigma .
\] In the other two, $(\mathbb Q_X-\mathbb Q_*)/b$ is bounded and Lipschitz in
$Y$ by \eqref{eq:PiBound}, and likewise for $(M-M_*)/b$. Each factor of
\eqref{eq:W} uses at most one ordinary derivative, and
$\partial_\theta^{-1}$ is bounded on mean-zero functions. The operators
are continuous in time by the same estimates.

Let $S(t,s)$ be the evolution of $\mathcal L$ and $Z^{(0)}(t)=S(t,0)Z(0)$.
Since $\|Z(0)\|_{4,\rho_0}$ is bounded independently of $N$,
the linear equation gives $\sup_{N,t}\|Z^{(0)}(t)\|_{4,\rho_0}<\infty$.
The operators $S(t,s)$ are bounded uniformly on both scales for
$0\le s\le t\le H$ and $0<\rho\le\rho_0$. In particular $Z^{(0)}=(0,0,w^{(0)})$.
We prove
\begin{equation}\label{eq:closeK}
 \sup_{0\le t\le H}\|Z(t)-Z^{(0)}(t)\|_{4,\rho_0/2}\le C_{T,H} b .
\end{equation}

Here are details of the iteration with loss of one derivative. Start at $Z^{(0)}$
and set
\[
 Z^{(n+1)}(t)=Z^{(0)}(t)+b\int_0^t S(t,s)\mathcal R(s,Z^{(n)}(s))\,ds .
\]
Use the ball of radius $1+\sup_{N,t}\|Z^{(0)}(t)\|_{4,\rho_0}$ about zero.
By \eqref{eq:lossK} the integrand without $b$ has bound and Lipschitz
constant $K_0/(\sigma-\rho)$ from the ball at radius $\sigma$ into the
$4,\rho$ space. Define the sequence $(a_n)$ by
\[
 a_0=6H/\rho_0,\qquad a_{n+1}=a_n(1-2^{-n-2}).
\]
With $\delta=\rho_0-\rho$ and $\kappa=4\sqrt2\,bK_0a_0$, we claim that for $t\le H$ and $t<a_n\delta$,
\begin{equation}\label{eq:picK}
 \|Z^{(n+1)}(t)-Z^{(n)}(t)\|_{4,\rho}
 \le bK_0a_0\kappa^n\left(\frac{\delta}{\delta-t/a_n}\right)^{1/2}.
\end{equation}
For $n=0$ use $\sigma=\rho_0$. On the indicated domain each previous
increment of index $i<n$ has square-root factor at most $2^{(i+2)/2}$,
so their sum stays below one for small $b$. At integration time $s$ take $\sigma=\rho+(\delta-s/a_n)/2$.
Then $\rho_0-\sigma=(\delta+s/a_n)/2>s/a_n$, so the inputs are in the
ball at radius $\sigma$ by induction. Since $a_{n-1}\ge a_n$, the preceding
increment at $\sigma$ has square-root factor at most
$(2\delta/(\delta-s/a_n))^{1/2}$. The Lipschitz bound then costs at most
\[
 2\sqrt{2\delta}\,bK_0\int_0^t(\delta-s/a_n)^{-3/2}\,ds
 \le \kappa\left(\frac{\delta}{\delta-t/a_n}\right)^{1/2}.
\]
This proves \eqref{eq:picK}. Since $a_n\ge a_0/2$, the series converges
uniformly for $t\le H$ at $\rho=\rho_0/2$ if $\kappa\le1/4$.
Passing to the limit in the $3,\rho_0/2$ norm gives \eqref{eq:mainK}
and \eqref{eq:closeK}. The iteration preserves reality and the prescribed
mean conditions. The solution is continuous in the $4,\rho_0/2$ norm
and continuously differentiable in the $3,\rho_0/2$ norm. Its spatial
derivatives of every fixed order have the same time regularity at smaller
radii.

\section{Norm inflation for smooth initial data}\label{sec:peak}

\begin{proof}[Completion of the proof of Proposition~\ref{prop:kelvin}]
\setlength{\abovedisplayskip}{8pt plus 2pt minus 2pt}
\setlength{\belowdisplayskip}{8pt plus 2pt minus 2pt}
\setlength{\belowdisplayshortskip}{8pt plus 2pt minus 2pt}
On the modes $k=\pm1$, replace $\mathbb Q_N$ by the constant projection $\mathbb Q(\xi_0)$
onto $\xi_0$. Their symbols differ by at most $C|\eta|/(N|\xi_0|)$, by direct
comparison for $2|\eta|\le N|\xi_0|$ and boundedness elsewhere. In
\eqref{eq:proj} at $X_*$ this replacement gives the pointwise projection
$\mathbb Q(\xi)$ onto $\xi(a,t)=A_*^T\xi_0$, since the modified $L_*$ on the line spanned
by $\xi_0$ is then multiplication by $J_*|\xi|^2/|\xi_0|^2$. Thus for $f$ supported on the modes $k=\pm1$ we have
\[
 \|(\mathbb Q_*-\mathbb Q(\xi))f\|_{H^3}
 \le C_{T,H}N^{-1}\|f\|_{H^4}.
\]
Indeed, subtract the products in \eqref{eq:proj} one factor at a time.
For the two inverses use
\[
 L_1^{-1}-L_2^{-1}=L_1^{-1}(L_2-L_1)L_2^{-1}.
\]
All other factors are bounded at both orders, and the single difference
$\mathbb Q_N-\mathbb Q(\xi_0)$ loses one derivative.

Since $\xi_t=-M_*^T\xi$ and $\operatorname{tr}M_*=0$, the field
\[
 W(a,\theta,t)=\chi(a)\frac{\xi^\perp}{|\xi|^2}\sin\theta
\]
solves $W_t=(2\mathbb Q(\xi)-I)M_*W$. Indeed,
\[
 \begin{gathered}
  (\xi^\perp)_t=M_*\xi^\perp,\\
  \xi^T M_*\xi+(\xi^\perp)^T M_*\xi^\perp=0.
 \end{gathered}
\]
The field $W$ has bounded $H^4$ norm since $|\xi|$ is bounded below and the derivatives
of $A_*$ are bounded. The difference $h=w^{(0)}-W$ satisfies
\[
 \left\{\begin{aligned}
 &h_t=(2\mathbb Q_*-I)M_*h+2(\mathbb Q_*-\mathbb Q(\xi))M_*W,\\
 &h(0)=-\frac{1}{N|\xi_0|^2}\nabla_a^\perp\chi\,\cos\theta .
 \end{aligned}\right.
\]
The initial data and forcing are $O_{T,H}(N^{-1})$ in $H^3$, the latter by the two-mode estimate.
Gronwall's inequality gives the same bound for $h$ on $[0,H]$. By \eqref{eq:closeK} and Sobolev embedding,
\begin{equation}\label{eq:Kerr}
 \sup_{0\le t\le H}\|w(t)-W(t)\|_\infty\le C_{T,H}(b+N^{-1}).
\end{equation}

By \eqref{eq:shear}, at $a=0$ the second component of $\xi^\perp/|\xi|^2$ equals
$(1+(T-t)^2)^{-1}$. Set
\[
 a_\pm=\pm\frac{\pi}{2N}e_1,\qquad x_\pm=X(a_\pm,t).
\]
The two phases are exactly $\pm\pi/2$. Since
$\nabla_a X_*(0,t)e_1=e_1$, we have
\[
 \begin{aligned}
  |x_+-x_-|&\le\frac{\pi}{N}\big(1+C_{T,H}(b+N^{-1})\big),\\
  |x_\pm|&\le C_{T,H}(b+N^{-1}).
 \end{aligned}
\]
The mean velocities differ by $O_{T,H}(N^{-1})$. For $|t-T|\le1$,
\eqref{eq:Kerr} and the bounded spatial derivative of the amplitude give
\[
 |U(x_+,t)-U(x_-,t)|
 \ge \frac{2b}{1+(T-t)^2}-C_{T,H}(b^2+N^{-1}).
\]
First decrease $b_0(T,H)$ and then increase $N$ for fixed $b$. Both
points lie in $B_4$, their distance is at most $2\pi/N$, and the right
side is at least $b/2$. Thus the quotient is at least
$b N^\alpha/(2(2\pi)^\alpha)$, with a constant independent of $T,H$.

At $t=0$ the perturbation $f=U(0)-u_*$ in \eqref{eq:packet} has
$\|f\|_\infty\le Cb/T$ and $\|\nabla f\|_\infty\le CbN$ with absolute
constants. Bounding increments by both $2\|f\|_\infty$ and the Lipschitz
bound gives, for $0<\gamma<1$,
\begin{equation}\label{eq:interp}
 [f]_{C^\gamma}\le (2\|f\|_\infty)^{1-\gamma}
                  \|\nabla f\|_\infty^\gamma .
\end{equation}
This proves the initial bound in \eqref{eq:peak}. Estimate \eqref{eq:uniform}
follows from \eqref{eq:trace}, \eqref{eq:closeK} and the bounded inverse
Jacobian matrix. One physical derivative costs at most $C_{T,H}N$.
For the $L^2$ bound use area preservation and
\[
 \int_{\R^2}|w(a,N\xi_0\cdot a,t)|^2\,da
 \le C\int_{\R^2}\|w(a,\cdot,t)\|_{H^1(\T)}^2\,da .
\]
Applying this trace estimate to products of the $\partial_i^X$ acting on the
profiles gives $U\in C([0,H];H^m)$ for each fixed $N$ and every integer
$m\ge0$. Continuity follows first in label variables and then in physical
variables by smooth approximation and the uniform bounds for $X$ and
its inverse on $[0,H]$.

Finally, the background has stream function $|z|^2e^{1-|z|^2}/4$, so the stream function
$\psi$ in \eqref{eq:packet} is Schwartz. Fix a smooth compactly supported $\zeta$ equal to one on $B_1$.
For each fixed $N$, $\nabla^\perp(\zeta(\cdot/R)\psi)$ converges in $H^4$ to $U(0)$ as
$R\to\infty$. Let $e$ be the difference between the global smooth Sobolev solution of planar Euler
for these compactly supported data \cite{MB} and $U$. The energy estimate through order four gives
\[
 \frac{d}{dt}\|e\|_{H^4}
 \le C\big(\|U\|_{H^5}+\|e\|_{H^4}\big)\|e\|_{H^4}.
\]
Indeed the leading transport terms integrate to zero, the pressure pairs
to zero and the products are bounded by Leibniz' rule and
$H^2\hookrightarrow L^\infty$. For fixed $N$, Gronwall's inequality up
to the first time $\|e\|_{H^4}=1$ bounds the error by
\[
 \|e(0)\|_{H^4}\exp\!\left(C\int_0^H(1+\|U(t)\|_{H^5})\,dt\right).
\]
For large $R$ this bound is below $1/2$, so convergence holds on $[0,H]$.
Estimates \eqref{eq:peak} and \eqref{eq:uniform} persist up to fixed factors by \eqref{eq:interp}.
The cutoff radius may depend on $N$ since the uncut solution already satisfies the uniform energy bound.
\end{proof}

\Needspace{9\baselineskip}
\begin{proof}[Proof of Theorem~\ref{th:smooth}]
From \eqref{eq:peak},
\[
 \frac{[U(T)]_{C^\alpha}}{\|U(0)\|_{C^\alpha}}
 \ge\frac{c_\alpha}{C_\alpha((bN^\alpha)^{-1}+T^{\alpha-1})}.
\]
First choose $T$ large and take $H=T+1$. Then fix an admissible $b$ and increase $N$ until this ratio exceeds $4M/\eps$. Set $d=\eps/(4\|U(0)\|_{C^\alpha})$. For $\lambda\ge1$ define
\[
\begin{aligned}
 u(x,t)&=d\lambda^{-\alpha}U(\lambda x,d\lambda^{1-\alpha}t),\\
 t_*&=\frac{T}{d\lambda^{1-\alpha}}.
\end{aligned}
\]
The pressure is multiplied by $d^2\lambda^{-2\alpha}$ at the rescaled arguments. The initial $C^\alpha$ norm is at most $\eps/4$, and $[u(t_*)]_{C^\alpha}=d[U(T)]_{C^\alpha}>M$. The initial velocity and vorticity satisfy
\[
\begin{aligned}
 \|u(0)\|_{L^2}&=d\lambda^{-1-\alpha}\|U(0)\|_{L^2},\\
 \|\omega(0)\|_{L^q}&=d\lambda^{1-\alpha-2/q}\|\operatorname{curl}U(0)\|_{L^q}.
\end{aligned}
\]
Both norms tend to zero as $\lambda\to\infty$. Increasing $\lambda$ ensures $t_*<\tau$, initial support compactly contained in $B_1$, and a sum of the two norms below $\eps/2$. Vorticity transport yields the asserted bound for all time.
\end{proof}

We finish by proving the assertion about lower H\"older exponents following Theorem~\ref{th:smooth}. Choose $q_j\uparrow q_\alpha$ and apply Theorem~\ref{th:smooth} with $q=q_j$, $\eps=1/j$, $M=j$ and $\tau$ smaller than both $1/j$ and $t_{j-1}$ for $j\ge2$, starting with $\tau<1$. Writing $u_j$ for the resulting solutions and $t_j$ for the observation times, we have $t_j\downarrow0$ and
\[
 \begin{aligned}
 \|u_j(0)\|_{C^\alpha}&<1/j,\\
 {}[u_j(t_j)]_{C^\alpha}&>j.
 \end{aligned}
\]
For each fixed $1\le q<q_\alpha$, eventually $q\le q_j$. Initial vorticity is supported in $B_1$, so $\sup_{t\ge0}\|\omega_j(t)\|_{L^q}\to0$. For $0<\beta<\alpha$ take $q=2/(1-\beta)$ in the preceding statement and apply \eqref{eq:morrey} at exponent $\beta$. This gives seminorm convergence. Averaging over unit disks gives $\|f\|_{L^\infty}\le C\|f\|_{L^2}+[f]_{C^\beta}$, so energy conservation yields supremum norm convergence as well.

\section{Loss of global H\"older regularity}\label{sec:global}

To prove Theorem~\ref{th:global} we shall prescribe a family of time intervals covering $(0,\infty)$ and assign a wave to each interval.

\subsection{Rescaling and stability estimates}
The energy allowed for each wave depends on those already chosen. We must therefore be able to reduce the energy of a wave without shortening its interval of growth.

\begin{samepage}
\begin{lemma}\label{lem:window}
Given $M>1$ and $\delta>0$, there exists $T=T(\alpha,M,\delta)\ge2$ with the following property. For every $t_*>0$, $S\ge t_*$, $0<\beta<\alpha$ and $\eta>0$, there exist $\ell\in(0,1)$ and a global smooth solution $V$ with smooth compactly supported initial velocity such that
\[
 \begin{aligned}
 \|V(0)\|_{C^\alpha}&<\delta,\\
 \sup_{0\le t\le S}\big(\|V(t)\|_{C^\beta}+\|V(t)\|_{L^2}\big)&<\eta.
 \end{aligned}
\]
Whenever $|t-t_*|\le t_*/T$, we have
\[
 [V(t)]_{C^\alpha(B_{4\ell})}>M.
\]
\end{lemma}
\end{samepage}
\begin{proof}
The time rescaling $t\mapsto \mu t$ with $\mu=T/t_*$ places the center of the interval in \eqref{eq:peak} of Proposition~\ref{prop:kelvin} at $t_*$. Under the corresponding velocity rescaling $V(x,t)=\mu\ell U(x/\ell,\mu t)$, the seminorm is multiplied by $\mu\ell^{1-\alpha}$. We choose $\ell$ so that $\mu\ell^{1-\alpha}bN^\alpha$ has a fixed value $M_0$.

First choose $M_0$ with $c_\alpha M_0>2M$, and then $T\ge2$ so large that $C_\alpha M_0T^{\alpha-1}<\delta/2$. Given $S\ge t_*$, we have $H=\mu S+1\ge T+1$. Fix $b\in(0,b_0(T,H)]$. For every sufficiently large $N$, take the solution $U$ of Proposition~\ref{prop:kelvin} and set
\[
\begin{aligned}
 \ell&=\left(\frac{M_0}{\mu bN^\alpha}\right)^{1/(1-\alpha)},\\
 V(x,t)&=\mu\ell U(x/\ell,\mu t).
\end{aligned}
\]
Then $V$ solves \eqref{eq:E} with pressure $\mu^2\ell^2p_U(x/\ell,\mu t)$, where $p_U$ is the pressure of $U$. Since $\ell\to0$, we may assume $\ell<1$. By \eqref{eq:peak},
\[
 \|V(0)\|_{C^\alpha}\le C_\alpha M_0((bN^\alpha)^{-1}+T^{\alpha-1}).
\]
The right hand side is less than $\delta$ once $C_\alpha M_0/(bN^\alpha)<\delta/2$. On the entire interval $|\mu t-T|\le1$ we have
\[
 [V(t)]_{C^\alpha(B_{4\ell})}\ge c_\alpha M_0.
\]
For $0\le t\le S$, by \eqref{eq:uniform} and \eqref{eq:interp},
\[
\begin{aligned}
 \|V(t)\|_{L^2}&\le C_{T,H}\mu\ell^2,\\
 \|V(t)\|_{C^\beta}&\le C_{T,H}\mu\ell^{1-\beta}N^\beta\\
 &\le C_{T,H,\mu,b,M_0}N^{(\beta-\alpha)/(1-\alpha)}.
\end{aligned}
\]
Since $\beta<\alpha$, both upper bounds tend to zero as $N\to\infty$. The lower bound holds throughout $|t-t_*|\le t_*/T$, even if the right endpoint exceeds $S$, because $T+1\le H$. Thus increasing $N$ to meet the bound $\eta$ leaves this interval unchanged.
\end{proof}

Once the size of a wave has been fixed, we can still translate it. The following estimate allows us to add it to a given flow with arbitrarily small error on a prescribed finite time interval.

\begin{samepage}
\begin{lemma}\label{lem:separate}
Let $U,V$ be smooth solutions with compactly supported initial velocities and put $\mathcal T_c V(x,t)=V(x-c,t)$. Let $u_c$ be the smooth solution with datum $U(0)+\mathcal T_cV(0)$. For fixed $S<\infty$ and every integer $k\ge4$,
\[
 \|u_c-U-\mathcal T_cV\|_{C([0,S];H^k)}\xrightarrow{|c|\to\infty}0.
\]
Moreover, for each bounded set $D$ and integer $m\ge0$, the $C^m$ norms of $\mathcal T_c V$ on $D$ and of $U$ on $c+D$ tend to zero uniformly on $[0,S]$.
\end{lemma}
\end{samepage}
\begin{proof}
The discrepancy in the Euler equation for $Z_c=U+\mathcal T_c V$ comes from the cross terms
\[
 R_c=U\cdot\nabla(\mathcal T_c V)+(\mathcal T_c V)\cdot\nabla U.
\]
We first show that $R_c\to0$ in $C([0,S];H^k)$. Since the trajectories of $U$ and $V$ on $[0,S]$ are compact in $H^{k+1}$, for $0<\eta<1$ each admits a finite $\eta$-net consisting of smooth compactly supported fields. All products between elements of the two nets and their derivatives vanish once the second net has been translated sufficiently far. By the algebra property of $H^k$,
\[
 \|f\cdot\nabla g\|_{H^k}
 \le C_k\|f\|_{H^{k+1}}\|g\|_{H^{k+1}} .
\]
Approximating both factors at each time by elements of the nets gives
\[
 \limsup_{|c|\to\infty}\sup_{0\le t\le S}\|R_c(t)\|_{H^k}
 \le C_{U,V,S,k}\eta .
\]
Letting $\eta\downarrow0$ proves the claim. The same approximation in $H^{m+2}$ and the embedding $H^{m+2}\hookrightarrow C^m$ give the last assertion of the lemma.

Put $e_c=u_c-Z_c$. Then
\[
\left\{\begin{aligned}
  & \partial_t e_c+\mathbb P\{(Z_c+e_c)\cdot\nabla e_c+e_c\cdot\nabla Z_c\}=-\mathbb P R_c,\\
  & e_c(0)=0.
\end{aligned}\right.
\]
For $|\gamma|\le k$, pairing the differentiated equation with $\partial^\gamma e_c$ eliminates the projection. Since $Z_c+e_c$ is divergence-free, the leading transport term integrates to zero. Commutator products have the form $\partial^\nu(Z_c+e_c)\nabla\partial^{\gamma-\nu}e_c$, where $0<|\nu|$ and $\nu_i\le\gamma_i$ for each $i$. The two orders add up to at most $k+1$, so the smaller one is at most $k-2$ and that factor is controlled in $L^\infty$. For $e_c\cdot\nabla Z_c$ we allow one additional derivative on $Z_c$. Thus
\[
 \frac d{dt}\|e_c\|_{H^k}\le C_k(\|Z_c\|_{H^{k+1}}+\|e_c\|_{H^k})\|e_c\|_{H^k}+\|R_c\|_{H^k}.
\]
At zeros of the norm the upper right derivative bound follows by integrating the inequality for $(\|e_c\|_{H^k}^2+\varepsilon^2)^{1/2}$ and letting $\varepsilon\downarrow0$. Translation invariance of the Sobolev norms gives a bound for $\sup_{0\le t\le S}\|Z_c(t)\|_{H^{k+1}}$ independent of $c$. While $\|e_c\|_{H^k}\le1$, Gronwall's inequality bounds it by $C_{U,V,S,k}S\sup_t\|R_c\|_{H^k}$. For sufficiently large $|c|$ this bound is below $1/2$, so continuity extends the estimate to $S$ and the claimed convergence follows.
\end{proof}

We use the following relative energy estimate \cite{BDLS} to determine how closely each partial sum of the initial velocities must approximate $u_0$ in $L^2$.

\begin{samepage}
\begin{lemma}\label{lem:relative}
Let $u$ be an admissible solution on $[0,S]$ and $v$ a smooth solution whose initial velocity is compactly supported. For $0\le t\le S$,
\[
 \|u(t)-v(t)\|_{L^2}\le\|u(0)-v(0)\|_{L^2}
 \exp\left(\int_0^t\|\nabla v(\tau)\|_{L^\infty}\,d\tau\right).
\]
\end{lemma}
\end{samepage}
\begin{proof}
Write $(\cdot,\cdot)$ for the $L^2$ inner product. Testing the weak equation for $u$ with $v$ gives
\[
 (u(t),v(t))-(u(0),v(0))
 =\int_0^t\{(u,\partial_\tau v)+\int_{\R^2}(u\otimes u):\nabla v\,dx\}\,d\tau .
\]
To justify the identity, one first takes a fixed smooth compactly supported solenoidal test field times a smooth function of time. A time cutoff and weak continuity give the endpoint terms. For a general $v$, consider the increasing finite-dimensional spaces spanned by the first $m$ elements of a countable family of smooth compactly supported solenoidal fields dense in the divergence-free subspace of $H^4$. Their orthogonal projections in $H^4$ converge uniformly on the compact trajectories of $v,v_t$ and commute with time differentiation. The finitely many time coefficients can be smoothed in $C^1$. The resulting fields converge to $v$ in $C^1([0,S];H^4)$. As $u\otimes u\in L^\infty_t L^1_x$ and the spatial gradients converge uniformly, we can pass to the limit in the identity.

Substitute $v_t=-\mathbb P(v\cdot\nabla v)$ and write $h=u-v$. Self-adjointness of the projection in $L^2$ and incompressibility of $u$ turn the time derivative pairing into $-(u,v\cdot\nabla v)$. Since $\int_{\R^2} h\cdot\nabla |v|^2\,dx=0$, the right hand side becomes $\int_0^t\int_{\R^2}(h\cdot\nabla v)\cdot h\,dx\,d\tau$. Expand the squared difference and use the energy bound for $u$ from time zero and energy equality for $v$ to get
\[
 \|h(t)\|_{L^2}^2\le \|h(0)\|_{L^2}^2+2\int_0^t\|\nabla v\|_{L^\infty}\|h\|_{L^2}^2\,d\tau .
\]
Apply Gronwall's inequality and take the square root. Here the gradient is measured in the Euclidean matrix norm.
\end{proof}

Let $u^{(i)}$ denote the smooth solution for the $i$th member of a sequence of compactly supported smooth data approximating $u_0$. Following \cite{Galeati}, we require
\begin{equation}\label{eq:tail}
\begin{gathered}
 D_i=\exp\left(-\int_0^i\|\nabla u^{(i)}(t)\|_{L^\infty} dt\right),\\
 \|u_0-u^{(i)}(0)\|_{L^2}\le2^{-i}D_i .
\end{gathered}
\end{equation}
By Lemma~\ref{lem:relative}, every admissible solution $u$ with datum $u_0$ on $[0,S]$ then satisfies, for each integer $i\ge S$,
\[
 \sup_{0\le t\le S}\|u(t)-u^{(i)}(t)\|_{L^2}\le 2^{-i}.
\]
This proves uniqueness whenever \eqref{eq:tail} holds. Even if $D_i$ decreases arbitrarily fast, we can impose this condition by choosing the tail after $u^{(i)}$ has been determined.

\subsection{Proof of Theorem~\ref{th:global}}\label{subsec:global-proof}

We begin with two observations which will also be used in Section~\ref{sec:local}. For any finite family of functions $f_j$ with pairwise disjoint supports,
\begin{equation}\label{eq:disjoint}
 \left\|\sum_j f_j\right\|_{C^\alpha}\le3\max_j\|f_j\|_{C^\alpha}.
\end{equation}
Indeed, at most one summand is nonzero at a point. At most two contribute to any increment, each bounded by its own seminorm times the distance to the power $\alpha$. 

Second, strong convergence of smooth solutions in $C_tL^2_x$ on each finite interval gives an energy-conserving weak solution. The estimate
\[
 \|u_j\otimes u_j-u\otimes u\|_{L^1}\le(\|u_j\|_{L^2}+\|u\|_{L^2})\|u_j-u\|_{L^2}
\]
allows passage to the limit against divergence-free test fields. The pressure is recovered by the distributional gradient decomposition, and strong convergence at each time transfers the energy equality to the limit.

For each $n\ge2$ we want the seminorm to exceed $9n$ at every time in $[1/n,n]$. To allow for the interaction of the waves, we apply Lemma~\ref{lem:window} with $M=10n$ and $\delta_n=\eps 2^{-n-5}$, obtaining $T_n$ independent of the center time. The intervals
\[
 \mathcal I_n(t_*)=\{t: |t-t_*|<t_*/T_n\},\qquad t_*\in[1/n,n],
\]
form an open cover of $[1/n,n]$. Choose a finite subcover for each $n$ and enumerate the intervals in order of increasing $n$. If $n(j)$ and $t_j$ denote the level and center of the $j$th interval, put
\[
 I_j=\mathcal I_{n(j)}(t_j)\cap[1/n(j),n(j)].
\]
The levels $n(j)$ tend to infinity by finiteness of each subcover, and the time horizons
$S_j=\max(j,n(j))$ are nondecreasing. The growth intervals $I_j$ are now fixed. We shall control the $j$th wave up to $S_j$ in the lower H\"older norm with exponent $\beta_{n(j)}$, where $\beta_n=\alpha(1-1/n)$.

We now choose the packets inductively. Let $u^{(0)}=0$. At the beginning of step $j$, the first $j-1$ initial velocities have been chosen. For $1\le i<j$, the exact solution $u^{(i)}$ from the sum of the first $i$ velocities determines $D_i$ in \eqref{eq:tail}. To meet all these approximation requirements we apply Lemma~\ref{lem:window} with
\[
 \eta=2^{-j}\min(\eps/4,1,D_1,\ldots,D_{j-1}),
\]
omitting the $D_i$ for $j=1$. With $n=n(j)$, $t_*=t_j$ and $S=S_j$, the lemma gives an isolated solution $v_j$ and a scale $\ell_j$ such that
\begin{align*}
 \|v_j(0)\|_{C^\alpha}&<\delta_n,\\
 \sup_{0\le t\le S_j}\|v_j(t)\|_{C^{\beta_n}}&<2^{-j},\\
 \|v_j(0)\|_{L^2}&<2^{-j}\min(\eps/4,1,D_1,\ldots,D_{j-1}),\\
 \inf_{t\in I_j}[v_j(t)]_{C^\alpha(B_{4\ell_j})}&>10n .
\end{align*}
The minimum of the seminorm over the closed interval $|t-t_j|\le t_j/T_n$ exists by smoothness, which gives the strict inequality for the infimum over $I_j$.

It remains to choose the center $c_j$. Write $\widetilde v_j=\mathcal T_{c_j}v_j$ and $K_j=B_{4\ell_j}(c_j)$. For $|c_j|$ large enough, both $K_j$ and the initial support of $\widetilde v_j$ lie outside $B_j$ and are separated from all the earlier initial supports and observation disks. Let $u^{(j)}$ be the solution with initial velocity $u^{(j-1)}(0)+\widetilde v_j(0)$. With $\gamma_j=2^{-j-5}$ we choose $c_j$ so that on $[0,S_j]$
\begin{gather}
 \|u^{(j)}-u^{(j-1)}-\widetilde v_j\|_{L^2}+\|u^{(j)}-u^{(j-1)}-\widetilde v_j\|_{C^j(\R^2)}<\gamma_j,\label{eq:approx}\\
 \begin{gathered}
 \|u^{(j-1)}\|_{C^j(K_j)}<\gamma_j,\\
 \|\widetilde v_j\|_{C^j(B_j\cup\bigcup_{i<j}K_i)}<\gamma_j.
 \end{gathered}\label{eq:old}
\end{gather}
Lemma~\ref{lem:separate} with $k=j+4$ and Sobolev embedding give all these bounds for sufficiently large $|c_j|$. Here the $C^j$ norm is the sum of the suprema of the derivatives through order $j$, and the embedding constant may depend on $j$. This fixes $u^{(j)}$ and hence $D_j$ for the next step.

We first verify convergence of the initial velocities. By \eqref{eq:disjoint}, the $C^\alpha$ norm of any finite tail starting at $j$ is at most $3\delta_{n(j)}$, which tends to zero. The $L^2$ norms form a summable series. The limit $u_0$ belongs to $\overline{C_c^\infty(\R^2)}^{\,C^\alpha}$ and is locally smooth since the sum is locally finite. Initial smallness follows from $3\delta_2+\eps/4<\eps$. Fix $S$ and $0<\beta<\alpha$. For large $j$ we have $S_j\ge S$ and $\beta_{n(j)}>\beta$. Splitting distances at one gives
\[
\begin{gathered}
 \|f\|_{C^\beta}\le 3\|f\|_{C^{\beta_{n(j)}}},\\
 \relax [f]_{C^\beta(B)}\le2\|f\|_{C^1(B)}
\end{gathered}
\]
where the second estimate holds on every ball $B$ independently of its radius. By \eqref{eq:approx} and conservation of the energy of the isolated flow,
\[
 \sup_{0\le t\le S}\|u^{(j)}-u^{(j-1)}\|_{L^2\cap C^\beta}
 \le C(2^{-j}+\gamma_j).
\]
Summation gives a limit $u\in C([0,S];L^2\cap C^\beta)$. Uniqueness of the $L^2$ limit makes these limits agree on overlapping intervals for all $S$ and $\beta$.

Local smoothness follows from the separation of the packets. For fixed $R>0$, integer $k\ge0$ and $j>\max(R,k,S)$ we have $\overline B_R\subset B_j$. On this ball \eqref{eq:old} bounds $\widetilde v_j$ by $\gamma_j$ in $C^k$, and \eqref{eq:approx} gives the same bound for $u^{(j)}-u^{(j-1)}-\widetilde v_j$. Thus $\|u^{(j)}-u^{(j-1)}\|_{C^k(\overline B_R)}\le2\gamma_j$ uniformly on $[0,S]$. Summation gives $u\in C([0,S];C^k(\overline B_R))$. The strong $C([0,S];L^2)$ convergence proved above thus gives an energy-conserving solution of \eqref{eq:E}.

For fixed $i$ and every $j>i$, the choice of $v_j$ gives $\|v_j(0)\|_{L^2}\le 2^{-j}D_i$. Summing over $j$ yields
\[
 \|u_0-u^{(i)}(0)\|_{L^2}\le\sum_{j>i}2^{-j}D_i=2^{-i}D_i .
\]
Uniqueness follows from \eqref{eq:tail}.

Finally, any fixed $t>0$ belongs to $[1/n,n]$ for all sufficiently large $n$. At each such level there is a $j$ with $t\in I_j$. Since $S_i\ge S_j$ for $i\ge j$, every later modification is controlled at this time. More precisely,
\[
\begin{aligned}
 &\|u(t)-\widetilde v_j(t)\|_{C^1(K_j)}\\
 &\quad\le \|u^{(j)}(t)-\widetilde v_j(t)\|_{C^1(K_j)}
 +\sum_{i>j}\|u^{(i)}(t)-u^{(i-1)}(t)\|_{C^1(K_j)}\\
 &\quad\le 2\sum_{i\ge j}\gamma_i .
\end{aligned}
\]
Using the $C^1$ bound for the H\"older seminorm on $K_j$ gives
\[
 [u(t)]_{C^\alpha}\ge [\widetilde v_j(t)]_{C^\alpha(K_j)}
      -4\sum_{i\ge j}\gamma_i>9n.
\]
Since $n$ can be arbitrarily large for each $t>0$, this proves \eqref{eq:loss}.\qed

\section{Compactly supported initial data}\label{sec:local}

For Theorems~\ref{th:local} and~\ref{th:sparse} the centers approach the origin, so the large translations of Section~\ref{sec:global} are no longer available. We follow each center under the velocity induced by the other packets. Since a common translation preserves difference quotients, only the variation of this velocity across the packet enters the estimate.

\subsection{Interaction of finitely many packets}
Fix $1\le q_0<q_\alpha$ and choose $\max(2,q_0)<q_1<q_2<\cdots\uparrow q_\alpha$. Take $\delta_n\downarrow0$ with $\delta_1<\eps/16$. For each $n\ge1$, Theorem~\ref{th:smooth} gives a smooth solution $U_n$ with initial support compactly contained in $B_1$, initial $C^\alpha$ norm below $\delta_n$ and seminorm greater than $10n$ at some $\sigma_n>0$. By the definition of the seminorm we may fix points $y_n^\pm$ at distance $d_n=|y_n^+-y_n^-|>0$ for which the quotient at $\sigma_n$ exceeds $10n$. Continuity in time then gives $0<\eta_n<1$ so that for all $\sigma\in[\sigma_n,(1+\eta_n)\sigma_n]$,
\begin{equation}\label{eq:template}
 |U_n(y_n^+,\sigma)-U_n(y_n^-,\sigma)|>8nd_n^\alpha.
\end{equation}
In this section $\sigma$ denotes rescaled time. Put $\Omega_n=\operatorname{curl} U_n$. Choose $R_n>1$ so that $B_{R_n}$ contains both test points and the vorticity supports for $0\le \sigma\le2\sigma_n$. This is possible by boundedness of the velocity on this interval. Constants $C_n$ may depend on the entire $n$th reference flow.

We place the packets at $z_j=e_1/(2j)$, where $e_1=(1,0)$ and $j\ge2$. We need consecutive observation times to have ratio tending to one, since the interval in \eqref{eq:template} may be arbitrarily short. We also want the times to decay faster than any inverse power of $j$ to compensate for the influence of the neighboring packets. Both requirements are met by
\[
 \tau_j=e^{-\sqrt j},\quad j\ge1.
\]
For the moment we may assign any reference flow $U_n$ to the index $j$. With this assignment understood, set
\[
 \lambda_j=\left(\frac{\sigma_n}{\tau_j}\right)^{1/(1-\alpha)}.
\]
The initial velocity of this packet is
\[
 v_{j,0}(x)=\lambda_j^{-\alpha}U_n\bigl(\lambda_j(x-z_j),0\bigr).
\]
The support of $v_{j,0}$ lies in $B_{1/\lambda_j}(z_j)$.
Since the centers now approach the origin, we choose the radii
relative to the gap $|z_j-z_{j+1}|=1/(2j(j+1))$.

For fixed $n$ we have $\lambda_j^{1-\alpha}\tau_j=\sigma_n$. Since $\tau_{j-1}/\tau_j\to1$, for all sufficiently large $j$ the rescaled image of $[\tau_j,\tau_{j-1}]$ lies in the interval of \eqref{eq:template}. Fix $\delta>0$ so small that
\[
 \max(1,|B_1|)\delta\sum_{j\ge2}j^{-2}<\eps/4.
\]
For every fixed $n$ and all sufficiently large $j$ we also have
\begin{equation}\label{eq:size}
\lambda_j^{-1}<10^{-3}j^{-2},\qquad R_n/\lambda_j<1/(32j^2).
\end{equation}
The scaling of the two norms gives
\begin{equation}\label{eq:smallj}
\begin{aligned}
 &\|v_{j,0}\|_{L^2}+\|\operatorname{curl}v_{j,0}\|_{L^{q_n}}\\
  &\quad=\lambda_j^{-1-\alpha}\|U_n(0)\|_{L^2}+
 \lambda_j^{1-\alpha-2/q_n}\|\Omega_n(0)\|_{L^{q_n}}\\
 &\quad<\delta j^{-2}.
\end{aligned}
\end{equation}
Both exponents are strictly negative and for fixed $n$, $\lambda_j$ grows faster than any power of $j$.

For a finite set $\mathcal I\subset\{2,3,\ldots\}$ assign a reference index $n(i)$ to each $i\in\mathcal I$, and let $u^{\mathcal I}$ be the global smooth Euler solution with initial velocity $\sum_{i\in\mathcal I}v_{i,0}$. The following estimate is uniform in the number and choice of all the other packets.

\Needspace{10\baselineskip}
\begin{samepage}
\begin{proposition}\label{prop:finite}
For each $n\ge1$ there is an integer $J_n\ge2$ with the following property. Suppose that every $i\in\mathcal I$ satisfies \eqref{eq:size} and \eqref{eq:smallj} with indices $i,n(i)$. If $j\in\mathcal I$, $n(j)=n$ and $j\ge J_n$, then for every $t\in[\tau_j,\tau_{j-1}]$ there are points $x_j^\pm\in B_{1/j}$ with $|x_j^+-x_j^-|=d_n/\lambda_j$ such that
\[
 \frac{|u^{\mathcal I}(x_j^+,t)-u^{\mathcal I}(x_j^-,t)|}
 {|x_j^+-x_j^-|^\alpha}>5n.
\]
The points may depend on $t$ and $\mathcal I$, but their distance depends only on $j$ and $n$.
\end{proposition}
\end{samepage}

\begin{proof}
We first estimate the exterior velocity uniformly in the assignment $i\mapsto n(i)$. Since neighboring centers are separated by $1/(2i(i+1))\ge1/(4i^2)$, \eqref{eq:size} ensures that the initial supports are pairwise disjoint and contained in $B_{1/2}$. For $1\le q\le q_1$, H\"older's inequality and \eqref{eq:smallj} give
\[
 \|\operatorname{curl}v_{i,0}\|_{L^q}\le\max(1,|B_1|)\delta i^{-2}.
\]
In particular the sums of the $L^2$ norms of the initial velocities and of the $L^{q_0}$ norms of their curls are each below $\eps/4$. Since $\lambda_i>1$, rescaling gives $\|v_{i,0}\|_{C^\alpha}<\delta_{n(i)}$. Thus \eqref{eq:disjoint} bounds the $C^\alpha$ norm of the sum by $3\delta_1$.

We transport each initial vorticity separately by the common flow of $u^{\mathcal I}$, writing $\omega_i^{\mathcal I}$ for the resulting components. Their sum is the total vorticity. We suppress the dependence of the exterior velocity and the moving coordinates on $\mathcal I$. By the Biot--Savart law,
\[
\begin{aligned}
 u^{\mathcal I}&=K*\omega_j^{\mathcal I}+F_j,\\
 F_j&=K*\sum_{i\in \mathcal I\setminus\{j\}}\omega_i^{\mathcal I}.
\end{aligned}
\]
Since $q_1>2$, $K\in L^{q_1/(q_1-1)}(B_1)$ and is bounded outside the disk. Splitting the convolution and using conservation of $L^1$ and $L^{q_1}$ for each component gives
\[
 \|u^{\mathcal I}\|_{L^\infty}+\|F_j\|_{L^\infty}\le C_0
\]
for some constant $C_0$ independent of $\mathcal I,j,n$.

For the $j$th packet we follow a single trajectory of the exterior velocity,
\[
\left\{\begin{aligned}
  & \dot X_j(t)=F_j(X_j(t),t),\\
  & X_j(0)=z_j.
\end{aligned}\right.
\]
For $i\ne j$, the distance $|z_i-z_j|=|i-j|/(2ij)$ gives
\[
 \frac{\lambda_i^{-1}}{|z_i-z_j|}
 \le 2\cdot10^{-3}\frac{j}{i|i-j|}\le4\cdot10^{-3}.
\]
Up to time $\tau_{j-1}$ the displacement of the center and of each fluid particle is at most $C_0\tau_{j-1}=o(j^{-2})$. Hence for large $j$ every $x$ with $|x-X_j(t)|\le1/(32j^2)$ lies at distance at least $cj^{-2}$ from the other vorticity supports. Since $|\nabla K(x)|\le C|x|^{-2}$,
\begin{equation}\label{eq:strain}
 \sup_{0\le t\le\tau_{j-1}}\|\nabla F_j(t)\|_{L^\infty(B_{1/(32j^2)}(X_j(t)))}\le C j^4 .
\end{equation}

For $j\in \mathcal I$ let $n$ be its assigned index. In the moving coordinates $y=\lambda_j(x-X_j(t))$ and $\sigma=\lambda_j^{1-\alpha}t$, define the rescaled vorticity by
\[
 \widetilde\omega_j(y,\sigma)=\lambda_j^{\alpha-1}\omega_j^{\mathcal I}(x,t).
\]
Since $K$ is homogeneous of degree $-1$,
\[
 \lambda_j^\alpha(K*\omega_j^{\mathcal I})(x,t)=(K*\widetilde\omega_j)(y,\sigma).
\]
\begin{samepage}
The chain rule gives
\[
\left\{\begin{aligned}
  & \partial_\sigma\widetilde\omega_j+(K*\widetilde\omega_j+E_j)\cdot\nabla_y\widetilde\omega_j=0,\\
  & \widetilde\omega_j(\cdot,0)=\Omega_n(\cdot,0),
\end{aligned}\right.
\]
where the exterior velocity in the moving frame is
\[
 E_j(y,\sigma)=\lambda_j^\alpha
 \big(F_j(X_j(t)+y/\lambda_j,t)-F_j(X_j(t),t)\big).
\]
\end{samepage}
The spatially constant part of the exterior velocity has disappeared. By \eqref{eq:size} the whole segment joining $X_j(t)$ to $X_j(t)+y/\lambda_j$ lies in the disk of \eqref{eq:strain} when $|y|\le R_n$. Hence for $0\le t\le\tau_{j-1}$,
\begin{equation}\label{eq:drift}
 \sup_{|y|\le R_n}|E_j(y,\sigma)|
 \le C R_n j^4\lambda_j^{\alpha-1}= C R_n j^4\tau_j/\sigma_n .
\end{equation}
For fixed $n$, this tends to zero as $j\to\infty$, uniformly over the other packets. Take $j$ large enough that
\[
 \lambda_j^{1-\alpha}\tau_{j-1}\le (1+\eta_n)\sigma_n\le2\sigma_n.
\]
Then $\nabla\Omega_n(\cdot,\sigma)$ is supported in $B_{R_n}$ throughout the rescaled interval, so \eqref{eq:drift} controls $E_j$ wherever $\nabla\Omega_n$ is nonzero.

Write $h_j=\widetilde\omega_j-\Omega_n$ and recall $U_n=K*\Omega_n$. Subtracting gives
\[
 (\partial_\sigma+(K*\widetilde\omega_j+E_j)\cdot\nabla_y)h_j=-(K*h_j+E_j)\cdot\nabla_y\Omega_n.
\]
Both transport velocities are divergence-free, so each of the supports of $\widetilde\omega_j$ and $\Omega_n$ has area at most $\pi$. Consequently $\|h_j\|_{L^1}\le2\pi\|h_j\|_{L^\infty}$. Splitting the convolution at radius one gives
\[
 \begin{aligned}
  \|K*h_j\|_{L^\infty}
  &\le \|K\|_{L^1(B_1)}\|h_j\|_{L^\infty}
   +\|K\|_{L^\infty(\R^2\setminus B_1)}\|h_j\|_{L^1}\\
  &\le C\|h_j\|_{L^\infty}.
 \end{aligned}
\]
Thus we need no bound on the diameter of the support of $\widetilde\omega_j$. Since $h_j(\cdot,0)=0$, integration along the characteristics of $K*\widetilde\omega_j+E_j$ gives, with $Z_j(\sigma)=\|h_j(\sigma)\|_{L^\infty}$,
\[
 \begin{aligned}
 Z_j(\sigma)&\le\int_0^\sigma\|\nabla\Omega_n(s)\|_{L^\infty}
 \big(CZ_j(s)+C_n j^4\tau_j\big)\,ds\\
 &\le C_n' j^4\tau_j.
 \end{aligned}
\]
Here we used \eqref{eq:drift} and Gronwall's inequality on the rescaled interval. The velocity decomposition reads
\[
 \begin{aligned}
  &\lambda_j^\alpha\Bigl(u^{\mathcal I}(X_j(t)+y/\lambda_j,t)-F_j(X_j(t),t)\Bigr)\\
  &\qquad=U_n(y,\sigma)+(K*h_j)(y,\sigma)+E_j(y,\sigma).
 \end{aligned}
\]
The last two terms together are bounded by $C_nj^4\tau_j$ on $B_{R_n}$. Choose $J_n$ large enough for all the preceding estimates and for this bound to be less than $nd_n^\alpha$ whenever $j\ge J_n$. Put $x_j^\pm=X_j(t)+y_n^\pm/\lambda_j$. Subtracting the velocities at these points cancels the common drift. The sum of the two errors is less than $2nd_n^\alpha$ in the rescaled difference, whereas the reference increment exceeds $8nd_n^\alpha$ by \eqref{eq:template}. Thus for $\tau_j\le t\le\tau_{j-1}$,
\begin{equation}\label{eq:pairs}
\begin{gathered}
 x_j^\pm\in B_{1/j},\\
 \frac{|u^{\mathcal I}(x_j^+,t)-u^{\mathcal I}(x_j^-,t)|}{(d_n/\lambda_j)^\alpha}>5n.
\end{gathered}
\end{equation}
The location follows from $|z_j|=1/(2j)$, the displacement bound and \eqref{eq:size}. The choice of $J_n$ is independent of the other packets.
\end{proof}

\subsection{Passage to the limit}
Proposition~\ref{prop:finite} applies to every finite subsum. We first use all the intervals $[\tau_j,\tau_{j-1}]$ for sufficiently large $j$. We then retain only a subsequence in order to impose the approximation condition \eqref{eq:tail}.

\begin{proof}[Proof of Theorem~\ref{th:local}]
Increase the thresholds $J_n$ of Proposition~\ref{prop:finite} so that \eqref{eq:size} and \eqref{eq:smallj} hold for every $j\ge J_n$ assigned $U_n$, and so that $2\le J_1<J_2<\cdots$. Set $n(j)=n$ when $J_n\le j<J_{n+1}$. Since the exterior estimates hold uniformly for arbitrary finite choices satisfying \eqref{eq:size} and \eqref{eq:smallj}, later assignments do not affect the earlier error bounds. Each reference flow occurs finitely often and $n(j)\to\infty$.

Take $\mathcal I=\{J_1,\ldots,M\}$ and let $M\to\infty$. By \eqref{eq:disjoint} the initial velocities converge in $C^\alpha$ to $u_0\in \overline{C_c^\infty(\R^2)}^{\,C^\alpha}$ and by \eqref{eq:smallj} also in $L^2$. The support is contained in $\overline B_{1/2}\subset B_1$ and the sum is locally finite away from zero. Fix $1\le q<q_\alpha$. For all sufficiently large $j$ we have $q_{n(j)}\ge q$. For these indices, H\"older's inequality on $B_1$ and \eqref{eq:smallj} give
\[
 \|\operatorname{curl}v_{j,0}\|_{L^q}\le\max(1,|B_1|)\delta j^{-2}.
\]
The remaining terms are smooth and finite in number. Vorticity transport thus yields
\[
 \sup_{t\ge0}\|\operatorname{curl}u^{\mathcal I}(t)\|_{L^q}
 \le \sum_{j\ge J_1}\|\operatorname{curl} v_{j,0}\|_{L^q}=:C_q<\infty .
\]
For $q=q_0$ we use the earlier smallness bound.

Fix $T<\infty$ and $2<q<q_\alpha$. Interpolation between the energy bound and the uniform velocity bound gives an $L^q$ estimate. Applying the $L^q$ bounds for Riesz transforms first to the Biot--Savart law and then to $\partial_tu^{\mathcal I}=-\mathbb P(u^{\mathcal I}\cdot\nabla u^{\mathcal I})$ gives
\[
\begin{gathered}
 \sup_{[0,T]}\|\nabla u^{\mathcal I}\|_{L^q}\le C_q',\\
 \sup_{[0,T]}\|\partial_tu^{\mathcal I}\|_{L^q} \le C(q)C_0\sup_{[0,T]}\|\nabla u^{\mathcal I}\|_{L^q}\le C_q'' .
\end{gathered}
\]
Put $\gamma=1-2/q$. Morrey's inequality gives a uniform spatial $C^\gamma$ bound. For the difference $f$ at two times, averaging on disks of radius $h$ gives
\[
 \|f\|_{L^\infty}\le C h^{-2/q}\|f\|_{L^q}+h^\gamma[f]_{C^\gamma}.
\]
First choose $h$ small, then shorten the time increment to obtain uniform equicontinuity in time.

Vorticity is supported in $B_{1+C_0T}$. The initial velocity is compactly supported, hence the total circulation vanishes and remains zero by transport. For $|x|\ge2(1+C_0T)$,
\[
 \begin{aligned}
  |u^{\mathcal I}(x,t)|
  &\le\int_{\R^2} |K(x-y)-K(x)|\,|\operatorname{curl}u^{\mathcal I}(y,t)|\,dy\\
  &\le C_T |x|^{-2}.
 \end{aligned}
\]
The $|x|^{-2}$ bound makes both the $L^\infty$ and the $L^2$ norms outside $B_R$ tend to zero as $R\to\infty$, uniformly in $\mathcal I$ and $t\in[0,T]$. Applying Arzelà--Ascoli on successive closed disks and taking a diagonal subsequence gives convergence in $C([0,T];L^\infty\cap L^2)$ on the plane. For each $0<\beta<\gamma$, convergence in $C([0,T];C^\beta)$ follows by interpolation from
\[
 [f]_{C^\beta}\le(2\|f\|_{L^\infty})^{1-\beta/\gamma}[f]_{C^\gamma}^{\beta/\gamma}.
\]
A diagonal extraction over positive integers $T$ and a sequence $q\uparrow q_\alpha$ gives a single subsequence converging to $u$ in
\[
 C([0,T];L^2\cap C^\beta)
\]
for every finite $T>0$ and each $0<\beta<\alpha$. As in Section~\ref{subsec:global-proof}, strong convergence in $C([0,T];L^2)$ allows us to pass to the limit in the nonlinear term and in the energy identity. In particular, $u$ solves \eqref{eq:E} with initial velocity $u_0$ and conserves energy.

\begin{samepage}
At each fixed time the curls converge in distributions, so duality gives the bounds for all $1<q<q_\alpha$. The limiting curl is thus locally integrable. Testing against compactly supported functions with supremum norm at most one also yields the $L^1$ bound. These bounds hold at every time, including the endpoints of the interval.\par
\end{samepage}

\begin{samepage}
Fix $j\ge J_1$. Along this subsequence, the points $x_j^\pm$ in \eqref{eq:pairs} may vary with $\mathcal I$, but their distance $d_{n(j)}/\lambda_j>0$ is fixed. The error in the quotient upon replacing $u^{\mathcal I}$ by $u$ is at most
\[
 2\|u-u^{\mathcal I}\|_{L^\infty}(\lambda_j/d_{n(j)})^\alpha,
\]
which tends to zero uniformly on $[\tau_j,\tau_{j-1}]$. Hence
\[
 \inf_{\tau_j\le t\le\tau_{j-1}}[u(t)]_{C^\alpha(B_{1/j})}\ge5n(j).
\]
\end{samepage}
Given $r>0$ and any prescribed bound, choose $j_0$ so large that $1/j_0<r$ and the lower bound exceeds it for every $j\ge j_0$. These intervals cover $(0,\tau_{j_0-1}]$, which proves \eqref{eq:local}.
\end{proof}

\begin{proof}[Proof of Theorem~\ref{th:sparse}]
We keep the same scales and reference flows and choose the initial packets inductively, with $j_1>J_1$ and $j_{k+1}>j_k+1$. Suppose that $j_1,\ldots,j_{k-1}$ have been chosen. For $1\le i<k$, let $u^{(i)}$ be the smooth solution with initial velocity $\sum_{\ell=1}^i v_{j_\ell,0}$ and define $D_i$ by \eqref{eq:tail}. Since these $D_i$ are now fixed, \eqref{eq:smallj} allows us to take $j_k$ so large that
\[
 \|v_{j_k,0}\|_{L^2}\le2^{-k}\min(1,D_1,\ldots,D_{k-1}).
\]
For $k=1$ the minimum is one. The resulting initial velocity differs from that of Theorem~\ref{th:local} since the initial supports are disjoint and the omitted packets are nonzero. Applying the preceding compactness argument to $u^{(k)}=u^{\mathcal I}$ with $\mathcal I=\{j_1,\ldots,j_k\}$ gives an energy-conserving solution with the same smallness, support and regularity properties and the same vorticity bounds.

For each $i$, summation gives
\[
 \begin{aligned}
 \|u_0-u^{(i)}(0)\|_{L^2}
 &\le \sum_{k>i}\|v_{j_k,0}\|_{L^2}\\
 &\le D_i\sum_{k>i}2^{-k}=2^{-i}D_i.
 \end{aligned}
\]
Lemma~\ref{lem:relative} yields uniqueness.

Since Proposition~\ref{prop:finite} gives \eqref{eq:pairs} for arbitrary finite subsums, the same limiting argument on each retained interval gives
\[
 \inf_{\tau_{j_k}\le t\le\tau_{j_k-1}}
 [u(t)]_{C^\alpha(B_{1/j_k})}\ge 5n(j_k).
\]
For any $r,\tau>0$ and all sufficiently large $k$, we have $B_{1/j_k}\subset B_r$ and the corresponding interval lies in $(0,\tau)$. The local seminorm is measurable, being the supremum of continuous difference quotients over a countable dense set of pairs. Each interval has positive length and $n(j_k)\to\infty$, so the essential supremum is infinite.
\end{proof}

\section*{Use of artificial intelligence}
The authors used ChatGPT (OpenAI) to prepare Figure~\ref{fig:kelvin},
polish the English prose, and search for relevant literature.
The authors have reviewed and verified the resulting material and take full responsibility for the content of the manuscript.

\interlinepenalty=10000

\end{document}